\documentclass[a4paper]{article}
\usepackage[margin=.8in]{geometry}
\usepackage{indentfirst}
\title{The Unbalanced Procrustes Problem Is NP-hard}

\author{Kevin Shu}
\newcommand{\UPP}{\textbf{UPP}}
\newcommand{\QUAD}{\textbf{QUAD}}

\usepackage{amssymb,amsmath,amsthm}
\usepackage{enumerate}
\usepackage{hyperref}
\usepackage[capitalize]{cleveref}
\usepackage{enumitem}
\usepackage{color}
\usepackage{cancel}
\usepackage[all, cmtip]{xy}
\usepackage{tikz}
\usetikzlibrary{shapes}
\usepackage{svg}
\usepackage{import}
\usepackage{optidef}

\usepackage[utf8]{inputenc} 
\usepackage[T1]{fontenc}    
\usepackage{hyperref}       
\usepackage{url}            
\usepackage{booktabs}       
\usepackage{amsfonts}       
\usepackage{nicefrac}       
\usepackage{microtype}
\usepackage{multirow}
\usepackage{xfrac}
\usepackage{titlesec}
\usepackage{caption}
\usepackage{subcaption}
\usepackage{amsmath} 
\usepackage{float}
\usepackage{algorithm}
\usepackage{algpseudocode}
\usepackage{multicol}

\titleformat{\subsubsection}
{\normalfont\normalsize\bfseries}{\thesubsubsection}{1em}{}

\usepackage{graphicx}

\usepackage{appendix}
\numberwithin{equation}{section}

\newcommand{\tr}{\mathrm{Tr}}

\newcommand{\inclu}[0] {\ar@{^{(}->}}

\newcommand{\diag}{{\rm diag}}

\newcommand{\R}{\mathbb{R}}
\newcommand{\Z}{\mathbb{Z}}

\newcommand{\Q}{\mathbb{Q}}

\newcommand{\sign}{\mathrm{sign}}

\DeclareMathOperator*{\conv}{conv}

\newcommand{\argmax}{\operatornamewithlimits{argmax}}

\newtheorem{thm}{Theorem}[section]
\newtheorem{theorem}{Theorem}[section]

\newtheorem{proposition}[thm]{Proposition}
\newtheorem{lemma}[thm]{Lemma}

\crefname{claim}{claim}{claims}
\Crefname{claim}{Claim}{Claims}
\crefname{lem}{lemma}{lemmas}
\Crefname{lem}{Lemma}{Lemmas}
\crefname{algorithm}{algorithm}{algorithms}
\Crefname{algorithm}{Algorithm}{Algorithms}

\usepackage{mathtools}

\usepackage[T1]{fontenc}
\usepackage{lmodern}

\DeclareMathOperator{\St}{St}
\DeclareMathOperator{\Gr}{Gr}

\begin{document}
\maketitle

\begin{abstract}
    The unbalanced orthogonal Procrustes problem (UPP) is the problem of finding an orthogonal projection which approximately maps a list of points in a higher dimensional space to a list of points in a lower dimensional space.
    Formally, given natural numbers $n,m,d$ with $m \le n$ and matrices $A \in \R^{d \times n}$ and $B \in \R^{d \times m}$, the problem is that of minimizing the function $\|AX-B\|_F$ over $X$ in the Stiefel manifold $\St^{n,m}$. Here, $\St^{n,m} = \{X \in \R^{n\times m} : X^{\intercal}X = I\}$, and the norm is the Frobenius norm.
    The problem has been studied since 1979, and several heuristic methods for this question have been proposed, but no efficient complete solution has been found.
    We explain this absence of a solution by showing that the UPP is NP-hard, even when $m$ is fixed to be $n-1$.
\end{abstract}

\section{Introduction}
The unbalanced orthogonal Procrustes problem (UPP) is a fundamental problem in optimization, which has the goal of finding a rotation and projection mapping a higher dimensional list of points onto a lower dimensional list of points \cite{GreenGower1979, tenBergeKnol1984, Park1991}.
Concretely, fix positive integers $m \le n$ and $d$. For $A \in \R^{d \times n}$ and $B \in \R^{d \times m}$, the UPP is the following optimization problem:
\begin{equation}
    \label{eq:UPP}
    \min_{X \in \St^{n,m}} \|AX - B\|^2.
\end{equation}
Throughout this paper, $\St^{n,m} = \{X \in \R^{n \times m} : X^{\intercal}X = I\}$ is the Stiefel manifold, and all norms are the Frobenius norm unless otherwise stated.
We think of the rows of $A$ as being higher dimensional points and the rows of $B$ as being corresponding lower dimensional points, and the goal of the UPP is to approximately map each higher dimensional point onto the associated low dimensional point.

\begin{figure}[ht]
    \centering
    \includegraphics[width=0.75\textwidth]{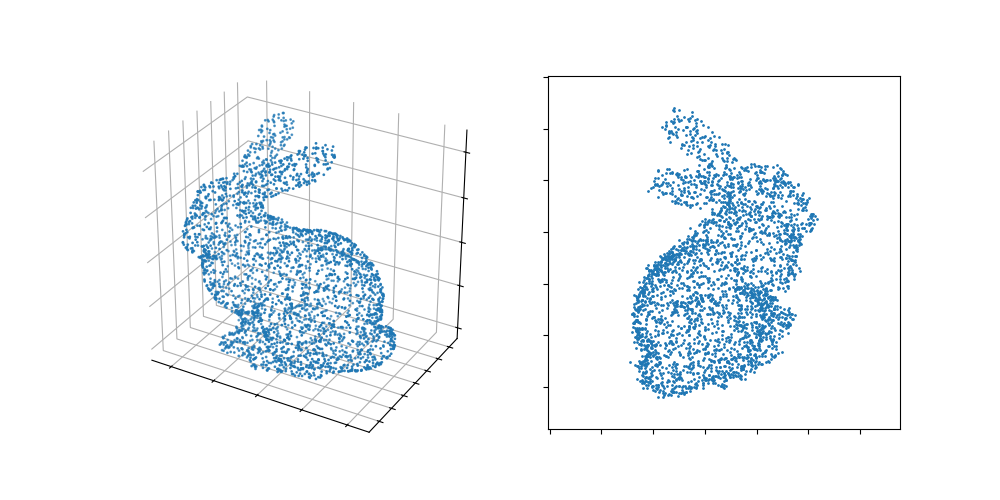}
    \caption{\emph{An instance of the UPP with $n = 3$ and $m = 2$. The rows of $A$ are points in $\R^3$ (left), and the rows of $B$ are the corresponding points in $\R^2$ (right), which here are a noisy orthogonal projection of the points on the left. The goal is to find $X \in \St^{3,2}$ so that the rows of $AX$ are as close as possible to the rows of $B$.}}
    \label{fig:upp_instance}
\end{figure}

The case when $m = n$ is the (balanced) orthogonal Procrustes problem, which has a known closed-form solution, and is closely related to Wahba's problem \cite{Wahba1965, Schonemann1966}.
Specifically, if we let $O(n) = \St^{n,n}$ be the orthogonal group, then a minimizer of $\|AX - B\|$ for $X \in O(n)$ is simply $UV^{\intercal}$, where $A^{\intercal}B = U\Sigma V^{\intercal}$ is the singular value decomposition of $A^{\intercal}B$.
Though the unbalanced version of the problem seems to be a slight modification of the balanced case, the unbalanced problem is in fact substantially more challenging to solve to global optimality.

The UPP has been studied closely in different contexts. A number of papers have given heuristic approaches to solving the UPP, but without global optimality guarantees for general instances. We discuss these approaches more in \cref{subsec:prior}.
There have also been many convex-optimization-based approaches to this problem, which we will discuss in greater detail in \cref{subsec:approximation}.
Until now, though, the complexity of the problem of finding the optimal value of the UPP, even up to numerical precision, was unknown.

In \cite{Nemirovski2007}, it was stated that a generalization of the UPP (where the objective is in the more general class of functions of the form $\|AXC-B\|^2$ over the orthogonal group) is NP-hard, but we found no proof of this in the literature until now.
We close this gap in the literature and explain the absence of any efficient globally optimal solution for the UPP by showing that an appropriate decision problem formulation of the UPP is in fact NP-hard.
\begin{theorem}
    The decision problem \UPP{} (formally defined in \cref{subsec:decision}) is NP-hard. This is even the case if $m$ is restricted to be $n-1$.
    \label{thm:UPPHard}
\end{theorem}
While it is known that more general quadratic optimization problems over the Stiefel manifold are NP-hard, those quadratic optimization problems are not constrained to have the particular form of the UPP.
This particular complexity result is of interest in part because the UPP is a natural problem and in part because many seemingly minor variations of the UPP are tractable.
We will discuss these variations of the UPP in greater detail in \cref{subsec:approximation}. In this sense, the UPP seems to be on the `boundary' of the NP-hard problems. This is also reflected in the fact that our proof does not yield any interesting results on hardness of approximation for the UPP. 

Our proof of hardness exploits a combination of geometric ideas to reduce the UPP to an optimization problem over a sphere, and then uses a surprising strong concavity result to further reduce it to optimization of a quadratic function on a hypercube.

\subsection{Prior work on the UPP}
\label{subsec:prior}
The UPP has been studied in many earlier works. The earlier studied (balanced) orthogonal Procrustes problem was first introduced in \cite{Schonemann1966, Wahba1965}. The unbalanced case was first considered in \cite{GreenGower1979, tenBergeKnol1984}, and many iterative methods were later produced to solve this problem (see \cite{ZhangYangShenYing2020, Park1991, EldenPark1999, ZhangDu2006} for a non-exhaustive list), though none with global optimality guarantees.
This problem was also cited as an example of a problem which was likely to have a `hidden convex' formulation \cite{Xia2020}.

A more general formulation of the UPP whose goal is to minimize an objective of the form $\|AXC - B\|^2$ (which can also be written as $\tr(EX^{\intercal}DX) + \tr(FX)$ for appropriate matrices $E$, $D$, and $F$) was considered in many works of Wolkowicz \cite{Wolkowicz2002,Wolkowicz2000}, and semidefinite programming relaxations were produced. Later work considered rounding algorithms for these semidefinite programming relaxations \cite{Nemirovski2007,So2011}. Other work showed that the semidefinite programming relaxation has the same optimal value as the UPP \cite{Cifuentes2022} in the case that $B$ is sufficiently close to $AX$ for some $X$ and $A$ is of full column rank. Note that there is a subtle point that in most of this work, $X$ is assumed to belong to the orthogonal group $O(n)$, and not to a more general Stiefel manifold, but this model still captures the Stiefel manifold case, as $\St^{n,m} = \{XC : X \in O(n)\}$, where $C \in \R^{n \times m}$ is the matrix $\begin{pmatrix} I_m \\ 0\end{pmatrix}$.

More generally, the study of optimization over the Stiefel manifold has had a long history, with the case of general quadratic functions over the Stiefel manifold having been shown to be NP-hard in \cite{LaiLimTang2026}. Even more generally, quadratically constrained quadratic optimization problems and their semidefinite programming relaxations have been studied intensively. The UPP example shows that even highly structured instances of quadratically constrained quadratic programming can be hard.

This problem and related ones have also been studied from the perspective of algebraic geometry \cite{friedman2026grassmann, YahlRodriguez2024}, though these works do not characterize the algebraic complexity of the UPP exactly.
The work of \cite{chandrasekaran2025lagrangian} considered Riemannian gradient-descent-based methods for solving the UPP to global optimality under an additional assumption, namely that of the existence of a Lagrangian dual section.

\section{Preliminaries and background}
\subsection{Equivalent formulations of the UPP and related problems}
\label{subsec:equivalent}
We will make frequent use of the following decomposition of the UPP objective:
\begin{equation}
    \|AX - B\|^2 = \langle A^{\intercal}A, XX^{\intercal}\rangle - \langle 2A^{\intercal}B, X\rangle + \|B\|^2.
\end{equation}
It will often be helpful during our discussion to reparameterize this objective; we can drop the constant term $\|B\|^2$, which does not affect the problem substantially, and we can write $P = A^{\intercal}A$ and $C = -2A^{\intercal}B$. Thus, the UPP is equivalent to the following problem:
\begin{equation}
    \min_{X \in \St^{n,m}} \langle P, XX^{\intercal}\rangle + \langle C, X\rangle.
\end{equation}

One reason this presentation of the optimization problem is appealing is that it is the sum of two objectives, each of which can be optimized over $\St^{n,m}$ in closed form.

For an arbitrary symmetric $P$, the minimizers of the function $\langle P, XX^{\intercal}\rangle$ are precisely those $X$ such that $XX^{\intercal}$ is the orthogonal projection onto the eigenspace associated to the $m$ smallest eigenvalues of $P$. In particular, an optimal $X$ can be computed by taking the eigenvalue decomposition of $P$.
 
For an arbitrary $C$, the minimizers of $\langle C, X\rangle$ are precisely those $X$ such that $X = -UV^{\intercal}$, where $C = U\Sigma V^{\intercal}$ is any singular value decomposition of $C$. This is essentially the balanced case of the UPP.

For this reason, we see that the UPP objective can be thought of as being the sum of two `easy' objectives over the Stiefel manifold, and one could hope the UPP could have a similar solution, though this seems to not be the case.

\subsection{Convex optimization approaches to the UPP}
\label{subsec:approximation}
We will devote some space to discussing convex-optimization-based approaches to the UPP, as these have been successful in a number of related contexts. For this, the previously stated formulation of the UPP is helpful:
\begin{equation}
    \min_{X \in \St^{n,m}} \langle P, XX^{\intercal}\rangle + \langle C, X\rangle.
\end{equation}
If we let $Z = XX^{\intercal}$, we can write this optimization problem as 
\begin{equation}
    \begin{aligned}
        \min \qquad& \left\langle \begin{pmatrix} 0 & \frac{1}{2}C^{\intercal}\\ \frac{1}{2}C & P \end{pmatrix}, \begin{pmatrix} I & X^{\intercal}\\ X & Z \end{pmatrix}\right\rangle \\
    \text{s.t. }\qquad & Z = XX^{\intercal},\\ 
                       & X \in \St^{n,m}.
    \end{aligned}
\end{equation}
Note that this implies that the UPP can also be viewed as optimization of a linear function over the set $W = \left\{\begin{pmatrix} I \\ X\end{pmatrix}\begin{pmatrix} I \\ X\end{pmatrix}^{\intercal} : X \in \St^{n,m}\right\}$. Our hardness results thus imply that optimization of linear functions over the convex hull of $W$ is NP-hard, and indicate that the membership problem for $\conv(W)$ is also  hard.

It is natural to try to consider SDP relaxations of the set $\conv(W)$. It is particularly natural in this context to relax the constraint $Z = XX^{\intercal}$ to $Z \succeq XX^{\intercal}$ (i.e. that $\begin{pmatrix} I & X^{\intercal}\\ X & Z \end{pmatrix} \succeq 0$). Another clear constraint is that $(XX^{\intercal})^2 = XX^{\intercal}$, so every eigenvalue of $XX^{\intercal}$ is either 0 or 1, and the rank of this matrix should be $m$. This suggests including the constraints that $Z \preceq I$ and $\tr(Z) = m$.

We arrive at the following relaxation of $\conv(W)$:
\[
    \conv(W) \subseteq \hat{W} \coloneqq \left\{\begin{pmatrix} I & X^{\intercal}\\ X & Z \end{pmatrix} : \begin{pmatrix} I & X^{\intercal}\\ X & Z \end{pmatrix} \succeq 0, Z \preceq I, \tr(Z) = m\right\}.
\]
The relaxation $\hat{W}$ has the property that if we project it onto either the $Z$ or $X$ coordinates, then it agrees with the projection of $\conv(W)$ onto those same coordinates.

There is an alternative way to arrive at a semidefinite programming relaxation of $W$: since the constraints defining $Z$ and $X$ are both quadratic, we can apply the Shor relaxation to the resulting quadratically constrained optimization problem. This system was studied in \cite{Wolkowicz2000, Wolkowicz2002}. This semidefinite programming formulation can be expressed as 
\begin{equation}
    \begin{aligned}
    \min \qquad& \Big\langle P, \sum_{i=1}^m Y_{ii}\Big\rangle + \langle C, X\rangle\\
    \text{s.t. }\qquad & \begin{pmatrix} 1 & x_1^{\intercal} & \cdots & x_m^{\intercal}\\ x_1 & Y_{11} & \cdots & Y_{1m}\\ \vdots & \vdots & \ddots & \vdots\\ x_m & Y_{m1} & \cdots & Y_{mm} \end{pmatrix} \succeq 0,\\
                       & \tr(Y_{ij}) = 1_{i = j} \text{ for } 1 \le i,j \le m, \qquad \sum_{i=1}^m Y_{ii} \preceq I,\\
                       & X = \begin{pmatrix} x_1 & \cdots & x_m \end{pmatrix} \in \R^{n \times m}, \qquad Y_{ij} \in \R^{n \times n}.
    \end{aligned}\label{eq:shor_relax}
\end{equation}
In fact, this semidefinite representation agrees with $\hat{W}$ in the sense that 
\[
    \begin{pmatrix} I & X^{\intercal}\\ X & Z \end{pmatrix} \in \hat{W} \quad \text{if and only if} \quad Z = \sum_{i=1}^m Y_{ii} \text{ for some } Y \text{ such that } (X, Y) \text{ is feasible for \eqref{eq:shor_relax}.}
\]

The later work \cite{Nemirovski2007, So2011} showed that this semidefinite programming relaxation satisfies the following approximation guarantees, not for the original UPP objective, but for a shifted version:
\begin{equation}
    \label{eq:shifted_guarantee}
    m\lambda_{max}(P) - u_{\mathrm{UPP}} \;\le\; m\lambda_{max}(P) - u_{\mathrm{SDP}} \;\le\; O(\log n)\,\bigl(m\lambda_{max}(P) - u_{\mathrm{UPP}}\bigr),
\end{equation}
where $u_{\mathrm{UPP}}$ and $u_{\mathrm{SDP}}$ denote the optimal values of the UPP and of \eqref{eq:shor_relax}, respectively.

The particular semidefinite programming relaxation using $\hat{W}$ cannot achieve any multiplicative approximation for the UPP objective, as there are instances where the SDP relaxation results in an objective value of 0, but the true UPP instance has a strictly positive optimal value. In particular, this implies that rounding schemes based on the noncommutative Grothendieck inequality from \cite{NaorRegevVidick2014, BandeiraKennedySinger2016}, which have been successful for approximating other orthogonally constrained optimization problems up to constant factors, are less effective here.
In some cases, though, it has been shown that if $B$ is sufficiently close to $AX$ for some $X \in \St^{n,m}$, then the SDP relaxation is in fact tight \cite{Cifuentes2022}.

Semidefinite programming approaches to problems related to the UPP have been quite successful. For example, if we consider optimization problems of the form
\begin{equation}
    \begin{aligned}
    \min \qquad& \langle A, X\rangle  \\
    \text{s.t. }\qquad & \langle B, X\rangle = c,\\
                       & X \in \St^{n,m},
    \end{aligned}
\end{equation}
then work of \cite{ramachandran2025hidden, chandrasekaran2025lagrangian, LiTam2000} implies that when $m < n$, the natural convex relaxation of this problem
\begin{equation}
    \begin{aligned}
    \min \qquad& \langle A, X\rangle  \\
    \text{s.t. }\qquad & \langle B, X\rangle = c,\\
                       & \|X\|_{op} \le 1
    \end{aligned}
\end{equation}
is tight for any $A,B \in \R^{n \times m}$ and $c \in \R$. Similarly, if we consider an optimization problem of the form
\begin{equation}
    \begin{aligned}
        \min \qquad& \langle A, XX^{\intercal}\rangle  \\
        \text{s.t. }\qquad & \langle B, XX^{\intercal}\rangle = c,\\
                       & X \in \St^{n,m},
    \end{aligned}
\end{equation}
then the following convex relaxation is tight for any $A, B \in \R^{n\times n}$, $c \in \R$:
\begin{equation}
    \begin{aligned}
        \min \qquad& \langle A, Z\rangle  \\
        \text{s.t. }\qquad & \langle B, Z\rangle = c,\\
                       & 0 \preceq Z \preceq I,\\
                       & \tr(Z) = m.
    \end{aligned}
\end{equation}

\subsection{Riemannian optimization approaches to the UPP}
The UPP is an interesting example of a Riemannian optimization problem (see \cite{Boumal2023} for a general reference for such questions). This is because the set $\St^{n,m}$ can be given the structure of a Riemannian manifold \cite{EdelmanAriasSmith1998}. The NP-hardness of this problem suggests that the landscape of this particular optimization problem may in general be quite complicated. It is of interest to know if there are classes of inputs for which Riemannian gradient descent with random initialization converges to the global minimum with high probability.
\section{Hardness of the UPP}
\label{sec:hardnessOne}
A complete proof that the UPP is NP-hard requires first formulating the UPP as a decision problem, and then producing a polynomial-time reduction from some NP-hard problem to that decision problem. We will lay this out more carefully in \cref{subsec:decision}. However, because our argument naturally uses operations over the real numbers (such as taking square roots), producing a formal reduction will require managing details related to rational approximations that detract from the central geometric nature of the argument.

For this reason, we will first present a reduction that works with real numbers to give the ideas of the proof, and then give a more detailed analysis that takes into account truncation errors resulting from approximating real numbers by rationals. We will present a high-level summary of our approach in this introduction to the section. Throughout this section, we will fix $m$ to be $n-1$.

The NP-hard problem we will be reducing from is that of maximizing an integer-coefficient quadratic form over the hypercube $H_m = \{-1,1\}^m$. To be explicit, given a matrix $Q \in \Z^{m\times m}_{sym}$, the optimization formulation of this problem is to maximize $x^{\intercal}Qx$ over $x \in H_m$. This problem is NP-hard because it restricts to the MAX-CUT problem in the case in which $Q$ is a graph Laplacian, and MAX-CUT was one of Karp's 21 NP-complete problems \cite{karp1972reducibility}.

To perform this reduction, we will show that when $m = n-1$, the UPP can be reduced to an optimization problem whose domain is the sphere, using the following lemma:
\begin{lemma}
    \label{lem:sphereReduction}
    For $P \in \R^{n \times n}_{sym}$ and $C \in \R^{n \times m}$ for $m = n-1$, let 
    \[
        u^* = \min_{X \in \St^{n,m}} \langle P, XX^{\intercal}\rangle + \langle C, X\rangle,
    \]
    and let 
    \[
        w^* = \max_{y : \|y\| = 1} y^{\intercal}Py + \big\|(I - yy^{\intercal})C\big\|_1,
    \]
    where $\|\cdot\|_1$ denotes the trace norm of a matrix, or in other words, the sum of the singular values of a matrix.
    Then, $u^* = \tr(P) - w^*$.
\end{lemma}
In this sense, the UPP is equivalent to the following optimization problem over the sphere:
\[
    \max_{y : \|y\| = 1} y^{\intercal}Py + \big\|(I - yy^{\intercal})C\big\|_1,
\]
where $P \in \R^{n \times n}_{sym}$ and $C \in \R^{n \times m}$ are arbitrary. This equivalent expression actually arises from geometric connections between the Stiefel manifold, the Grassmannian manifold, and the sphere, as we discuss later.

Let $y_{[m]}$ denote the projection of $y \in \R^n$ onto its first $m$ coordinates.
Our ultimate choice of $P$ and $C$ will allow us to further decompose this objective into the following form:
\[
    y_{[m]}^{\intercal}Qy_{[m]} + \lambda p(y),
\]
where $\lambda \in \R$, and for some $c,g \in \R^m$,
\[
    p(y) = -y_{[m]}^{\intercal}\diag(g)y_{[m]} + \left\|(I - yy^{\intercal})\begin{pmatrix}\diag(c)\\0\end{pmatrix} \right\|_1.
\]

The purpose of this decomposition is as follows: $p(y)$ is actually invariant under diagonal sign changes of $y$, i.e. under the transformation sending $y$ to $Dy$ for $D$ a diagonal matrix with $\pm 1$ diagonal entries. Thus, the set of global maximizers of $p(y)$ will be invariant under this sign symmetry. By choosing $g$ and $c$ appropriately, we will actually ensure that the set of maximizers of $p(y)$ on the sphere consists of exactly those points such that
\[
    y_{[m]} \in  \frac{1}{\sqrt{2m}}H_m.
\]

Because $p(y)$ has these maximizers, we can view $p(y)$ as a `penalty' function, meant to penalize points for being too far away from the set $\frac{1}{\sqrt{2m}} H_m$.
Indeed, by choosing $\lambda$ to be a large number, we will be able to ensure that every maximizer of the full objective $y_{[m]}^{\intercal}Qy_{[m]} + \lambda p(y)$
is approximately in the set $\frac{1}{\sqrt{2m}}H_m$.

Precisely, if we let $\sign(y_{[m]}) \in H_m$ denote the $\pm 1$ vector of signs of $y_{[m]}$ (where the sign of 0 is taken arbitrarily), then any maximizer of the combined objective must satisfy $\|y_{[m]} - \frac{1}{\sqrt{2m}} \sign(y_{[m]})\| < \epsilon$, for some $\epsilon$ depending on $\lambda$. If $\epsilon$ is made small enough, then this will ensure that $y_{[m]}^{\intercal}Qy_{[m]} - \frac{1}{2m} \sign(y_{[m]})^{\intercal}Q\sign(y_{[m]}) < \frac{1}{2m}$, and so $\sign(y_{[m]})$ will be a maximizer of $x^{\intercal}Qx$ over $H_m$ (since $Q$ has only integer entries).

One difficulty of this operation is to ensure that $p(y)$ is maximized at precisely the right set of points. To do this, we will actually use a surprising technical lemma.

Recall that for any $M$, $\|M\|_1 = \tr(\sqrt{M^{\intercal}M})$, so $\|(I - yy^{\intercal})C\|_1 = \tr\left(\sqrt{C^{\intercal}(I - yy^{\intercal})C}\right)$ whenever $\|y\|=1$.
Define the simplex $\Delta^m = \{s \ge 0 : \sum s_i \le 1\}$.
For $s \in \Delta^m$, let $T_c(s) = \tr\sqrt{\diag(c)^{\intercal}(I-\sqrt{s}\sqrt{s}^{\intercal})\diag(c)}$, where the square root is taken entrywise.
\begin{lemma}
    \label{lem:strong_concav}
    For any $c \in \R^m$ with $c_i > 0$ for each $i$, let $G$ be an $m \times m$ symmetric matrix with $G_{ij} = \frac{c_ic_j}{2(c_i+c_j)}$. Then
    $T_c(s)$ is $\mu$-strongly concave with 
    \[
        \mu = \lambda_{min}(G).
    \]

    Moreover, $\mu > 0$ as long as all of the entries of $c$ are distinct.
\end{lemma}

Let $s_0 = \frac{1}{2m}(1,1,\dots,1) \in \Delta^m$, and note that the function $T_c(s) - \langle \nabla T_c(s_0), s\rangle$ will be $\mu$-strongly concave and also maximized uniquely at the point $s_0$.
If we let $s = y_{[m]}^2$ (where the square is taken entrywise) and $g = \nabla T_c(s_0)$, then 
\[
    T_c(s) - \langle g, s\rangle = p(y).
\]
This means that the function $p(y)$ is maximized exactly when $y_{[m]}^2 = s_0$, which occurs exactly at the points in $\frac{1}{\sqrt{2m}} H_m$. This strong concavity also allows us to ensure that the dependence of the $\epsilon$ on $\lambda$ described above is effective, and that a $\lambda$ with polynomial bit complexity will suffice to accomplish the desired result.

We will complete the real-valued reduction in \cref{subsec:realReduction}; define the relevant decision problem in \cref{subsec:decision}; complete the construction of the rational version in \cref{subsec:construction}; and finally give some remaining computational details in \cref{subsec:computing}.

\subsection{Reduction to optimization over the sphere}
\label{subsec:sphereReduction}
In this subsection, we will aim to prove \cref{lem:sphereReduction}.
We will begin with the formulation of the UPP objective that was discussed in \cref{subsec:equivalent}:
\[
    \langle P, XX^{\intercal}\rangle + \langle C, X \rangle.
\]

The matrix $XX^{\intercal}$ is an orthogonal projection in the sense that $(XX^{\intercal})^2 = XX^{\intercal}$. We denote by $\Gr^{n,m} = \{Z \in \R^{n\times n}_{sym} : Z^2 = Z, \tr(Z) = m\}$, and refer to this set as the Grassmannian. This presentation of the Grassmannian is a fundamental object in the study of real algebraic geometry.  It is particularly noteworthy that when $m = n-1$, the Grassmannian is isomorphic to projective space. This amounts to the concrete observation that 
\[
    \Gr^{n,n-1} = \{I - yy^{\intercal} : \|y\| = 1, y \in \R^n\}.
\]
For this reason, it will simplify our considerations to try to reparametrize the entire UPP so that the decision variable lies in the sphere.

To this end, note that if we let $Z = XX^{\intercal}$, then
\[
    \min_{X \in \St^{n,m}} \langle P, XX^{\intercal}\rangle + \langle C, X \rangle = 
    \min_{Z \in \Gr^{n,m}} \left(\langle P, Z\rangle + \min_{\substack{X \in \St^{n,m}\\ XX^{\intercal} = Z}}\langle C, X\rangle\right).
\]
We can solve the inner optimization in closed form:
\[
\min_{\substack{X \in \St^{n,m}\\ XX^{\intercal} = Z}}\langle C, X\rangle = -\|ZC\|_1,
\]
where $\|\cdot\|_1$ again denotes the trace norm. This follows because we have that if $X_0 \in \St^{n,m}$ satisfies $X_0X_0^{\intercal}=Z$, then any $X$ such that  $XX^{\intercal}=Z$ is of the form $X_0Q$ for some $Q \in O(m)$. So we have that
\[\min_{\substack{X \in \St^{n,m}\\ XX^{\intercal} = Z}}\langle C, X\rangle = \min_{Q \in O(m)}\langle X_0^{\intercal}C, Q\rangle = -\|X_0^{\intercal}C\|_1 = -\|ZC\|_1,\]
where the last equality follows because every nonzero singular value of $X_0^{\intercal}C$ is also one of $ZC$.

Further substituting $Z = I - yy^{\intercal}$ into the above expression and simplifying yields the following:
\[
    \min_{X \in \St^{n,m}} \langle P, XX^{\intercal}\rangle + \langle C, X \rangle = \tr(P) - (\max_{y  : \|y\| = 1} y^{\intercal}Py + \|(I-yy^{\intercal})C\|_1).
\]

This shows \cref{lem:sphereReduction}.

\subsection{Strong concavity lemma}
In this subsection, our goal will be to prove \cref{lem:strong_concav}. The integral representation which is essential to the proof uses ideas which have previously been seen in showing that certain functions satisfy operator concavity. It is an interesting question whether this lemma can be seen as part of that larger context.

For $s \in \Delta^m$, recall that $T_c(s) = \tr\sqrt{\diag(c)^{\intercal}(I-\sqrt{s}\sqrt{s}^{\intercal})\diag(c)}$.
We will first use the following integral representation of the square root (which can be derived from \cite[Section~1.5]{Bhatia2007}):
    \[
        \sqrt{x} = \frac{1}{2\pi}\int_{0}^{\infty} t^{-1/2}\log\left(1+\frac{x}{t}\right) dt.
    \]
    Note that this equation can be seen to hold up to a constant factor using the $u$-substitution $t = xu$, and the constant factor can be determined by integration for the case $x=1$.

    Let $M(s) = \diag(c)^{\intercal}(I-\sqrt{s}\sqrt{s}^{\intercal})\diag(c)$, and let $\lambda_i(s) = \lambda_i(M(s))$ be the $i^{th}$ largest eigenvalue of $M(s)$, where we count with multiplicity.
    We then have that 
    \begin{align*}
        T_c(s) &= \sum_{i=1}^m \sqrt{\lambda_i(s)}\\
             &= \frac{1}{2\pi}\int_{0}^{\infty} t^{-1/2}\sum_{i=1}^m \log(1+\frac{\lambda_i(s)}{t}) dt\\
             &= \frac{1}{2\pi}\int_{0}^{\infty} t^{-1/2}\log(\prod_{i=1}^m (1+\frac{\lambda_i(s)}{t})) dt\\
             &= \frac{1}{2\pi}\int_{0}^{\infty} t^{-1/2}\log(\det(I + M(s)/t)) dt.
    \end{align*}

    Note that
    \[
        M(s) = \diag(c)^2-\diag(c)\sqrt{s}\sqrt{s}^{\intercal}\diag(c),
    \]
    so by the matrix determinant lemma,
    \begin{align*}
        \det(I + M(s)/t) &= \det((I + \diag(c)^2/t)-\frac{1}{t}\diag(c)\sqrt{s}\sqrt{s}^{\intercal}\diag(c))\\
                         &= \det(I + \diag(c)^2/t)(1-\frac{1}{t}\sqrt{s}^{\intercal}\diag(c)(I + \diag(c)^2/t)^{-1}\diag(c)\sqrt{s})\\
                         &= \det(I + \diag(c)^2/t)\left(1-\sum_{i=1}^m \frac{c_i^2}{t+c_i^2} s_i\right).
    \end{align*}

    Thus,
    \begin{align*}
        T_c(s) &= \frac{1}{2\pi}\int_{0}^{\infty} t^{-1/2}\log(\det(I + \diag(c)^2/t)) dt +
        \frac{1}{2\pi}\int_{0}^{\infty} t^{-1/2}\log(1-a(t)^{\intercal}s) dt,
    \end{align*}
    where $a(t)_i = \frac{c_i^2}{t+c_i^2}$.

    Now, by differentiating under the integral sign (and using the dominated convergence theorem), we can compute the Hessian of this function of $s$ as long as $\sum_{i=1}^m s_i < 1$:
    \begin{align*}
        \nabla^2 T_c(s) &= -\frac{1}{2\pi}\int_{0}^{\infty} t^{-1/2}\frac{a(t)a(t)^{\intercal}}{(1-a(t)^{\intercal}s)^2} dt.
    \end{align*}
    Note that for $t > 0$, $0 \le a(t)^{\intercal}s < 1$ (the lower bound following from nonnegativity of $s$ and $a(t)$, and the upper bound following from H\"older's inequality). Hence, we obtain the upper bound 
    \begin{align*}
        \nabla^2 T_c(s) \preceq -\frac{1}{2\pi}\int_{0}^{\infty} t^{-1/2}a(t)a(t)^{\intercal}dt.
    \end{align*}
    Computing this integral explicitly yields that 
    \begin{align*}
        \nabla^2 T_c(s) \preceq -G
    \end{align*}
    for all $s \in \Delta^m$ with $\sum_{i=1}^m s_i < 1$. In particular, $\nabla^2 T_c(s) \preceq - \mu I$ for all $s$ in the interior of $\Delta^m$, which means that $T_c(s)$ is $\mu$-strongly concave by definition.

    Finally, we note that $G$ is a \emph{generalized Cauchy matrix} \cite{Fiedler2010}, and that these matrices are positive definite so long as all of the $c_i$ are distinct.

 \subsection{Real-valued reduction}
\label{subsec:realReduction}
We will complete our reduction from quadratic maximization over the hypercube to the UPP in this section. Throughout, $n = m+1$, and $\|Q\|_{op}$ denotes the operator norm of $Q$.

\begin{lemma}
    \label{lem:realReduction}
    Fix a nonzero quadratic form $Q \in \Z^{m\times m}_{sym}$ with integer coefficients, and let $v^*$ be the maximum value of $Q$ over $x \in H_m$. Let $c \in \R^m$ be an arbitrary vector with positive, distinct entries, and let $T_c$ be defined as above. Let $\mu$ be defined as in \cref{lem:strong_concav}.
    Choose $\lambda \ge \frac{300 m^4 \|Q\|_{op}^3}{\mu}$, and define the following:
    \[
        s_0 = \frac{1}{2m}(1,\dots, 1),
    \]
    \[
        g = \nabla T_c(s_0),
    \]
    \[
        P = \begin{pmatrix} Q - \lambda \diag(g) & 0 \\ 0 & 0\end{pmatrix} \in \R^{n\times n}_{sym},
    \]
    \[
        C = \begin{pmatrix} \lambda \diag(c) \\ 0 \end{pmatrix} \in \R^{n \times m}.
    \]

    Let $u^*$ be the optimal value of the following optimization problem:
    \[
        \min_{X \in \St^{n,m}} \langle P, XX^{\intercal}\rangle + \langle C, X\rangle.
    \]
    Let $p^* = -\langle g, s_0\rangle + T_c(s_0)$. We then have that  
    \[
        0 \le 2m (\tr(P) - \lambda p^* - u^*) - v^* \le \frac{1}{2}.
    \]
    In particular,
    \[
        v^* = \lfloor 2m (\tr(P) - \lambda p^* - u^* ) \rfloor.
    \]
\end{lemma}
Note that this implies that if we know the value of $u^*$ for any given $c$ and we know the operator norm of $Q$, then we can uniquely determine the value of $v^*$.
\begin{proof}
    We have already seen that 
    \[
        \tr(P) - u^*= \max_{y : \|y\| = 1} y^{\intercal}Py + \|(I - yy^{\intercal})C\|_1.
    \]

    Our choice of $P$ and $C$ allows us to write 
    \[
        y^{\intercal}Py + \|(I - yy^{\intercal})C\|_1 = y_{[m]}^{\intercal}Q y_{[m]} + \lambda p(y),
    \]
    where
    \[
        p(y) = - y_{[m]}^{\intercal}\diag(g)y_{[m]} + \|(I - yy^{\intercal})\begin{pmatrix}\diag(c)\\0\end{pmatrix}\|_1.
    \]

    Moreover, if we let $s = y_{[m]}^2 \in \Delta^m$ (where the square is taken entrywise), then
    \begin{equation}
        \label{eq:penaltyInS}
        p(y) = -\langle g, s\rangle + T_c(s).
    \end{equation}

    Let $\hat{x} = \argmax_{x \in H_m} x^{\intercal}Qx$, and note that if we input $y_{[m]} = \frac{1}{\sqrt{2m}}\hat{x}$ into the objective, we obtain
    \[
        \frac{1}{2m}v^* + \lambda p^*,
    \]
    which is at most $\tr(P) - u^*$ since $u^*$ is the minimum value of the UPP.

    Thus, 
    \[
        v^* \le 2m (\tr(P) - \lambda p^* - u^*).
    \]

    It remains to argue that for any unit vector $y$, 
    \begin{equation}
        \label{eq:upperGoal}
        y_{[m]}^{\intercal}Q y_{[m]} + \lambda p(y) \le \frac{1}{2m}(v^* + \frac{1}{2}) + \lambda p^*.
    \end{equation}
    This would imply that $2m (\tr(P) - u^* - \lambda p^*) \le v^* + \frac{1}{2}$, which, together with the previous inequality, gives the lemma.

    Let $s = y_{[m]}^2$, and note that since $-\langle g, s\rangle + T_c(s)$ is $\mu$-strongly concave on $\Delta^m$ by \cref{lem:strong_concav} and has vanishing gradient at $s_0$, 
    \begin{equation}
        \label{eq:strongConcavity}
        p(y) = -\langle g, s\rangle + T_c(s) \le p^* - \frac{\mu}{2} \|s - s_0\|^2.
    \end{equation}

    Let $\epsilon = \frac{1}{10 m^2\|Q\|_{op}}$, so that $\lambda\mu\epsilon^2 \ge 3\|Q\|_{op}$ by our choice of $\lambda$.
    It suffices to show that \eqref{eq:upperGoal} holds at any maximizer of the objective, and we will show that any maximizer of the objective must satisfy the property that for every $i \le m$, $(y_i^2 - \frac{1}{2m})^2 \le \epsilon^2$.
    Suppose to the contrary that for some $i \le m$, $(y_i^2 - \frac{1}{2m})^2 > \epsilon^2$, so that $\|s - s_0\|^2 \ge (y_i^2 - \frac{1}{2m})^2 > \epsilon^2$. Then,
    \[
        \lambda p(y) < \lambda \left(p^* - \frac{\mu\epsilon^2}{2}\right) \le \lambda p^* - \frac{3}{2}\|Q\|_{op}.
    \]
    On the other hand, $y_{[m]}^{\intercal}Qy_{[m]} \le \|Q\|_{op}\|y_{[m]}\|^2 \le \|Q\|_{op}$, and $v^* = \hat{x}^{\intercal}Q\hat{x} \ge -\|Q\|_{op}\|\hat{x}\|^2 = -m\|Q\|_{op}$. Therefore,
    \[
        y_{[m]}^{\intercal}Q y_{[m]} + \lambda p(y) < -\frac{1}{2}\|Q\|_{op} + \lambda p^* \le \frac{1}{2m}v^* + \lambda p^*,
    \]
    which shows that any $y$ where $(y_i^2 - \frac{1}{2m})^2 > \epsilon^2$ for some $i$ cannot maximize the objective.

    It remains to show that if for every $i \le m$, $(y_i^2 - \frac{1}{2m})^2 \le \epsilon^2$, then \eqref{eq:upperGoal} holds.
    For this, we have the global bound that
    \[
        y_{[m]}^{\intercal}Q y_{[m]} + \lambda p(y) \le 
        y_{[m]}^{\intercal}Q y_{[m]} + \lambda p^*,
    \]
    and therefore it suffices to show that $y_{[m]}^{\intercal}Q y_{[m]} \le \frac{1}{2m}(v^*+\frac{1}{2})$. Let $x = \sign(y_{[m]}) \in H_m$ and let $z = \frac{1}{\sqrt{2m}}x$, so that $z^{\intercal}Qz = \frac{1}{2m}x^{\intercal}Qx \le \frac{1}{2m}v^*$. For each $i \le m$, since $y_i$ and $z_i$ have the same sign,
    \[
        |y_i - z_i| = \left|\sqrt{s_i} - \frac{1}{\sqrt{2m}}\right| = \frac{|s_i - \frac{1}{2m}|}{\sqrt{s_i} + \frac{1}{\sqrt{2m}}} \le \sqrt{2m}\,\epsilon,
    \]
    and so $\|y_{[m]} - z\| \le \sqrt{2}\,m\epsilon$. Also, $\|y_{[m]} + z\| \le \|y_{[m]}\| + \|z\| \le 1 + \frac{1}{\sqrt{2}}$. Since $Q$ is symmetric,
    \[
        y_{[m]}^{\intercal}Q y_{[m]} - z^{\intercal}Qz = (y_{[m]} - z)^{\intercal}Q(y_{[m]}+z) \le \|Q\|_{op} \cdot \sqrt{2}\,m\epsilon\cdot \left(1 + \frac{1}{\sqrt{2}}\right) = (1+\sqrt{2})\,m\epsilon\|Q\|_{op} \le \frac{1}{4m}.
    \]
     Hence $y_{[m]}^{\intercal}Q y_{[m]} \le \frac{1}{2m}v^* + \frac{1}{4m}$, which implies \eqref{eq:upperGoal}.

\end{proof}

\subsection{Decision problem formulation}
\label{subsec:decision}
To formally prove that the UPP is NP-hard, we will need to first formalize the UPP as a language that can be expressed as a set of strings in a finite alphabet:
\[
    \UPP = \{(A,B,u) : A \in \mathbb{Q}^{d \times n}, B\in \Q^{d \times m}, u\in \Q, \exists X \in \St^{n,m}, \|AX - B\|^2 \le u\}.
\]
Each rational number should be thought of as a pair of integers written in binary. Note that it is not clear from this definition that $\UPP$ is in the class NP, as, in principle, the optimizer of the UPP instance may include irrational entries, even if it has a rational objective value and the inputs are all rational. It is likely possible to produce an `approximate' version of the UPP language which ensures that a rational solution of polynomial size is always possible, but we will not pursue this here.

\UPP{} is the decision problem which we will show is NP-hard in the proof of \cref{thm:UPPHard}.

One modification that will make our calculation simpler is that we will only consider maximizing quadratic forms that have been given an explicit integer matrix factorization:
\[
    \QUAD = \{(R,v) \in \mathbb{Z}^{k \times m} \times \mathbb{Z} : \exists x \in H_m,\; x^{\intercal}R^{\intercal}Rx \ge v\}.
\]
This is NP-hard because MAX-CUT can be formulated as an instance of this problem where $R$ is the vertex-edge incidence matrix of a graph.

To formally show that the UPP is NP-hard, we would need to find a polynomial-time algorithm which, for any pair $(R,v)$ such that $R$ is an integer matrix and $v$ is an integer, outputs a triple $(A,B,u)$, and there exists $x \in H_m$ such that $x^{\intercal}R^{\intercal}Rx \ge v$ if and only if there exists some $X \in \St^{n,m}$ such that $\|AX - B\|^2 \le u$. 
The instance of the UPP that we ultimately construct will essentially be a rational approximation of the construction that is outlined in \cref{subsec:realReduction}, but we will need to control the quality of the approximation that we can obtain in polynomial time.

\subsection{A rational construction}
\label{subsec:construction}
Fix an instance $(R, v) \in \Z^{k \times m} \times \Z$, and let $Q = R^{\intercal}R$. We will first enumerate some properties of a UPP instance $(A,B,u)$ and show that these properties imply that $(R,v) \in \QUAD$ if and only if $(A,B,u) \in \UPP$. In the following section, we will show that we can compute, in polynomial time, an instance that satisfies these properties.

For the purposes of this construction, we will let $c \in \Z^m$ be an integer vector with distinct positive coordinates (for concreteness, we will let $c_i = i$ for each $i = 1, \dots, m$, though many other choices work). We will let $G$ be the $m\times m$ symmetric matrix defined in \cref{lem:strong_concav} (where $G_{ij} = \frac{c_ic_j}{2(c_i+c_j)}$).

We will let 
\begin{align}
    q &= \max\Bigl\{1,\ \max_{i} \sum_{j=1}^m |Q_{ij}|\Bigr\}, \label{eq:q}\\
    \tilde \mu &= \frac{\det(G)}{\tr(G)^{m-1}}, \label{eq:mu0}\\
    \lambda &\ge \frac{300\, m^4 q^3}{\tilde \mu}\text{ and } \lambda = \ell^2, \ell \in \Z. \label{eq:lambda}
\end{align}
Here, $q$ is a computable upper bound on the operator norm of $Q$, $\tilde \mu$ is a computable lower bound on the strong concavity parameter of $T_c$, and $\lambda$ is the weight of the penalty parameter of the optimization problem we will ultimately state (which for computational purposes we will assume is the square of an integer $\ell$). Clearly, we can compute each of these quantities in polynomial time, so we will not discuss their computation further.

Recalling the definitions of $T_c$ and $s_0$ in \cref{sec:hardnessOne}, we will let $g = \nabla T_c(s_0)$ and $p^* = -\langle g, s_0\rangle + T_c(s_0)$, as in \cref{lem:realReduction}.
Define $\delta = \frac{1}{500\, m \lambda}$; we will let $\tilde g \in \Q^m$ and $\tilde p^* \in \Q$ satisfy the following approximation guarantees:
\begin{align}
    \label{eq:accuracy}
    0 \le g_i - \tilde g_i \le \delta \text{ for } i = 1, \dots, m, \qquad\text{and}\qquad  0 \le p^* - \tilde p^* \le \delta,\\
    \label{eq:rationalSquare}
    \tilde g_i = -\gamma_i^2 \text{ with } \gamma_i \in \Q \setminus \{0\} \text{ for }i=1,\dots,m.
\end{align}
That is, we will assume that each entry of $\tilde g$ is the negative of a square of a rational number.
\Cref{lem:algo} in \cref{subsec:computing} shows that we can compute $\gamma$ and $\tilde p^*$ satisfying these conditions in polynomial time.

We will now define the matrices involved in the construction:
\begin{equation}
    \label{eq:AB}
    A = \begin{pmatrix} R & 0 \\ \ell\,\diag(\gamma) & 0 \end{pmatrix} \in \Q^{(k+m) \times n}, \qquad
    B = \begin{pmatrix} 0 \\ -\frac{\ell}{2}\diag(c_1/\gamma_1,\dots,c_m/\gamma_m) \end{pmatrix} \in \Q^{(k+m)\times m}.
\end{equation}
The input factor $R$ is used verbatim as the first block of $A$, the second block is diagonal, and the last column of $A$ is zero. Given the values of each $\gamma_i$ and $\ell$, $A$ and $B$ are also clearly computable in polynomial time.

Finally, we will define the threshold parameter in our UPP instance. Let 
\[
    K_0 = \frac{\lambda}{4}\sum_{i=1}^m \frac{c_i^2}{\gamma_i^2} + \|R\|^2 - \lambda\sum_{i=1}^m \tilde g_i - \lambda \tilde p^*,
\]
which is clearly computable in polynomial time since each term is computable in polynomial time given the values of $\lambda$, $\tilde p^*$, and $\tilde g_i$. We will let
\begin{equation}
    \label{eq:vprime}
    u = K_0 - \frac{v}{2m}.
\end{equation}

We will now show that these properties are sufficient to define a reduction from \QUAD{} to \UPP{}.
In the next section, we will show that we can find $(A,B,u)$ satisfying \eqref{eq:q}--\eqref{eq:vprime} in polynomial time, and that will complete the proof that \UPP{} is NP-hard.

\begin{proposition}
    \label{prop:reduction}
    Let $(A,B,u)$ be defined from $(R,v)$ and $c$ by \eqref{eq:q}--\eqref{eq:vprime}. Then $(R,v) \in \QUAD$ if and only if $(A,B,u) \in \UPP$.
\end{proposition}
\begin{proof}
    Let $v^*$ be the maximum value of $x^{\intercal}R^{\intercal}Rx$ on $H_m$, and let $u^*$ be the minimum value of $\|AX - B\|^2$ on $\St^{n,m}$. We will ultimately show that 
    \begin{equation}
        \label{eq:mainIneq}
        0 \le 2m(K_0 - u^*) - v^* < 1. 
    \end{equation}
    If this is true, then the proposition follows: $(R,v) \in \QUAD$ if and only if $v \le v^*$, and since $v$ and $v^*$ are integers, \eqref{eq:mainIneq} implies that $v \le v^*$ if and only if $v \le 2m(K_0 - u^*)$. This in turn is true if and only if $u^* \le K_0 - \frac{v}{2m} = u$, which is to say that $(A,B,u) \in \UPP$.

    Let
    \[
        \tilde P = \begin{pmatrix} R^{\intercal}R - \lambda\diag(\tilde g) & 0 \\ 0 & 0 \end{pmatrix} \in \Q^{n\times n}_{sym}, \qquad
        C = \begin{pmatrix} \lambda \diag(c) \\ 0\end{pmatrix} \in \Q^{n\times m}.
    \]

    A direct computation shows that 
    \[
        A^{\intercal}A = \tilde P, \qquad A^{\intercal}B = -\tfrac12 C,
    \]
    and therefore that 
    \[
        \|AX - B\|^2 = \langle \tilde P, XX^{\intercal}\rangle + \langle C, X\rangle + \frac{\lambda}{4}\sum_{i=1}^m \frac{c_i^2}{\gamma_i^2}.
    \]
    Let $w^*$ be the optimal value of the optimization problem
    \[
        \max_{y : \|y\| = 1} y^{\intercal}\tilde Py + \|(I - yy^{\intercal})C\|_1,
    \]
    so by \cref{lem:sphereReduction}, $u^* = \tr(\tilde P) + \frac{\lambda}{4}\sum_{i=1}^m \frac{c_i^2}{\gamma_i^2}  - w^*$. Note that $\tr(\tilde P) = \|R\|^2 - \lambda \sum_{i=1}^m \tilde g_i$.
    Inputting these constants into \eqref{eq:mainIneq} shows that it is equivalent to 
    \[
        0 \le 2m(w^* - \lambda \tilde p^*) - v^* < 1, 
    \]
    or in other words
    \begin{equation}
        \label{eq:kappaGoal}
        \frac{v^*}{2m} \le w^* - \lambda \tilde p^* < \frac{v^* + 1}{2m}.
    \end{equation}
    We will now show \eqref{eq:kappaGoal}.

    Let \[
        \tilde{p}(y) = -y_{[m]}^{\intercal}\diag(\tilde g)y_{[m]} + \left\|(I - yy^{\intercal})\begin{pmatrix}\diag(c)\\0\end{pmatrix}\right\|_1,
    \]
    so that the objective can be written
    \[
        y_{[m]}^{\intercal}R^{\intercal}Ry_{[m]} + \lambda \tilde{p}(y).
    \]

    Let $\hat{x}$ be a maximizer of $x^{\intercal}R^{\intercal}Rx$ on $H_m$. The first inequality in \eqref{eq:kappaGoal} will follow from inputting $y_{[m]} = \frac{\hat{x}}{\sqrt{2m}}$ into the objective. For this input, $y_{[m]}^{\intercal}R^{\intercal}Ry_{[m]} = \frac{1}{2m}v^*$, and the entrywise square of $y_{[m]}$ is $s_0$, so by \eqref{eq:penaltyInS} (which holds with $\tilde g$ in place of $g$), $\tilde p(y) = T_c(s_0) - \langle \tilde g, s_0\rangle$. We see that for this input, the objective is 
    \[
        \frac{v^*}{2m} + \lambda\bigl(T_c(s_0) - \langle \tilde g, s_0\rangle\bigr) = \frac{v^*}{2m} + \lambda p^* + \lambda\langle g - \tilde g, s_0\rangle \ge \frac{v^*}{2m} + \lambda \tilde p^*,
    \]
    where the inequality uses that $\tilde p^* \le p^*$ and that $\langle g - \tilde g, s_0\rangle \ge 0$; both hold by \eqref{eq:accuracy}, since $\tilde g_i \le g_i$ for each $i$ and the entries of $s_0$ are nonnegative. Since $w^*$ is the maximum of the objective, we have $w^* - \lambda \tilde p^* \ge \frac{v^*}{2m}$.

    On the other hand, to show that $2m(K_0 - u^*) < v^* + 1$, or equivalently the second inequality in \eqref{eq:kappaGoal}, we need to argue that for every $y$ such that $\|y\| = 1$, $y_{[m]}^{\intercal}R^{\intercal}Ry_{[m]} + \lambda \tilde{p}(y) < \frac{v^* + 1}{2m} + \lambda \tilde p^*$.

    For this, we first recall that if we let 
    \[
        p(y) = -y_{[m]}^{\intercal}\diag(g)y_{[m]} + \left\|(I - yy^{\intercal})\begin{pmatrix}\diag(c)\\0\end{pmatrix}\right\|_1,
    \]
    where $g = \nabla T_c(s_0)$, then our real reduction, \cref{lem:realReduction} (applied with $Q = R^{\intercal}R$, and using that $\lambda \ge \frac{300 m^4 q^3}{\tilde \mu} \ge \frac{300 m^4 \|Q\|_{op}^3}{\mu}$), shows that for any $y$, 
    \begin{equation}
        \label{eq:realSlack}
        y_{[m]}^{\intercal}R^{\intercal}Ry_{[m]} + \lambda p(y) \le \frac{v^* + \frac{1}{2}}{2m} + \lambda p^*.
    \end{equation}
    Indeed, the left-hand side is at most its maximum over the unit sphere, which in the notation of \cref{lem:realReduction} is $\tr(P) - u^*$, and the lemma states that $2m(\tr(P) - u^* - \lambda p^*) \le v^* + \frac{1}{2}$.
    
    On the other hand, \eqref{eq:accuracy} gives
    \[
        p^* \le \tilde p^* + \delta,
    \]
    and for all $y$ such that $\|y\| = 1$,
    \[
        |\tilde p(y) - p(y)| = \Bigl|\sum_{i=1}^m (g_i - \tilde g_i)\,y_i^2\Bigr| \le \|\tilde g - g\|_{\infty}\sum_{i=1}^m y_i^2 \le \delta,
    \]
    so, using that $\lambda \delta = \frac{1}{500m}$,
    \begin{align*}
        y_{[m]}^{\intercal}R^{\intercal}Ry_{[m]} + \lambda \tilde p(y) 
        &\le y_{[m]}^{\intercal}R^{\intercal}Ry_{[m]} + \lambda p(y) + \lambda\delta\\
        &\le \frac{v^* + \frac{1}{2}}{2m} + \lambda p^* + \lambda\delta\\
        &\le \frac{v^* + \frac{1}{2}}{2m} + \lambda \tilde p^* + 2\lambda\delta\\
        &= \frac{v^* + \frac{1}{2} + \frac{1}{125}}{2m} + \lambda \tilde p^*\\
        &< \frac{v^* + 1}{2m} + \lambda \tilde p^*,
    \end{align*}
    where the last step uses that $\frac 12 + \frac{1}{125} = \frac{127}{250} < 1$. Taking the maximum over $y$ gives the second inequality in \eqref{eq:kappaGoal}, as desired.
\end{proof}

\subsection{Computing the construction}
\label{subsec:computing}
The last details that we need to consider are how we can compute $\tilde{g}$ and $\tilde{p}^*$ satisfying \eqref{eq:accuracy} and \eqref{eq:rationalSquare} in polynomial time.
We show this in the following lemma.
\begin{lemma}
    \label{lem:algo}
    There is an algorithm, running in a time which is polynomial in the bit complexity of the pair $(R, v)$, that outputs rational $\tilde{g}$ and $\tilde{p}^*$ satisfying \eqref{eq:accuracy} and \eqref{eq:rationalSquare}.
\end{lemma}
\begin{proof}
    We will start by considering $\tilde{p}^*$, which is meant to approximate $-\langle g, s_0\rangle + T_c(s_0)$. Note that
    \[
        T_c(s_0) = \tr\left(\sqrt{\diag(c)^2 - \frac{cc^{\intercal}}{2m}}\right).
    \]
    The inner matrix $M = \diag(c)^2 - \frac{cc^{\intercal}}{2m}$ is rational and can be computed in polynomial time. Also note that if $c_{min}$ is the smallest entry of $c$ and $c_{max}$ the largest, then $c_{max}^2 I \succeq M \succeq \frac{1}{2}c_{min}^2 I$, since $M = \diag(c)(I - \sqrt{s_0}\sqrt{s_0}^{\intercal})\diag(c)$ and each eigenvalue of $(I - \sqrt{s_0}\sqrt{s_0}^{\intercal})$ is between 1 and $\frac{1}{2}$.

    Given such a rational matrix, we can find a rational matrix $S$ approximating $\sqrt{M}$ that is simultaneously diagonalizable with $M$ with the following guarantee in polynomial time:
    \[
        \sqrt{M} - \eta I \preceq S \preceq \sqrt{M}, \qquad \text{where } \eta = \frac{c_{min}^2}{16\, m^2 c_{max}^2}\,\delta.
    \]
    For example, write $M = c_{max}^2(I - E)$, where $0 \preceq E \preceq \bigl(1 - \frac{c_{min}^2}{2c_{max}^2}\bigr)I$, and truncate the binomial series $\sqrt{1-x} = 1 - \sum_{j \ge 1}\alpha_j x^j$, whose coefficients $\alpha_j$ are positive rational numbers that sum to $1$ \cite[Section~6.8.1]{Higham2008}: let
    \[
        S = c_{max}\Bigl(I - \sum_{j=1}^{N}\alpha_jE^j\Bigr) - \eta I, \qquad \text{where } N = \left\lceil \frac{2c_{max}^2}{c_{min}^2}\ln\frac{c_{max}}{\eta}\right\rceil.
    \]
    The omitted terms are positive semidefinite and sum to at most $\eta I$, so $S$ satisfies the guarantee above. Moreover, $S$ is a polynomial in $M$ of degree $N$, and $N$ is polynomial in $m$ and $\log(1/\delta)$ since $c_i = i$, so $S$ can be computed with polynomially many bit operations.

    If we let $\tilde \tau = \tr(S)$, then we see that
    \[
        \tilde \tau \le \tr\left(\sqrt{M}\right) \le \tilde \tau + \frac{1}{2}\delta,
    \]
    since $m\eta \le \frac{1}{2}\delta$.

    Also, given some $\tilde g$ such that $0 \le g_i - \tilde g_i \le \frac{1}{2m}\delta$ for each $i$, we have
    \[
        -\frac{1}{2}\delta \le -\langle g, s_0\rangle + \langle \tilde g, s_0\rangle \le 0,
    \]
    since the entries of $s_0$ are nonnegative and sum to $\frac{1}{2}$, so
    \[
        0 \le -\langle g, s_0\rangle - \Bigl(-\langle \tilde g, s_0\rangle - \frac{1}{2}\delta\Bigr) \le \frac{1}{2}\delta.
    \]
    Given $\tilde g$ satisfying $0 \le g_i - \tilde g_i \le \frac{1}{2m}\delta$, we can therefore compute
    \[
        \tilde{p}^* = -\langle \tilde g, s_0\rangle - \frac{1}{2}\delta + \tilde \tau
    \]
    in polynomial time, and this will satisfy the required properties for $\tilde{p}^*$; namely, combining the last inequality with the bounds on $\tilde \tau$ gives $0 \le p^* - \tilde p^* \le \delta$.

    It therefore remains to compute $\tilde g$ satisfying $0 \le g_i - \tilde g_i \le \frac{1}{2m}\delta$ and such that the entries of $\tilde g$ are negatives of squares of nonzero rational numbers in polynomial time. For this, we note that
    \[
        g = \nabla T_c(s_0) = -\frac{1}{2}\diag(c)M^{-1/2}c,
    \]
    which follows from the chain rule and the fact that $\nabla_M \tr(\sqrt{M}) = \frac{1}{2}M^{-1/2}$.
    From this, and our approximation guarantee for $S$, we see that letting $\hat{g} = -\frac{1}{2}\diag(c)S^{-1}c$ gives a rational vector (which can be computed in polynomial time by Gaussian elimination) satisfying
    \[
        |\hat g_i - g_i| \le \frac{1}{2}\, c_{max}\, \|S^{-1} - M^{-1/2}\|_{op}\, \|c\| \le \frac{2\sqrt{m}\, c_{max}^2}{c_{min}^2}\,\eta \le \frac{1}{8m}\delta \qquad \text{for } i = 1, \dots, m.
    \]
    Here, the second inequality uses that $\|c\| \le \sqrt{m}\,c_{max}$ and that $\|S^{-1} - M^{-1/2}\|_{op} \le \frac{4\eta}{c_{min}^2}$. The latter holds because $S$ and $\sqrt{M}$ are simultaneously diagonalizable, their corresponding eigenvalues differ by at most $\eta$, and all of these eigenvalues are at least $\frac{1}{\sqrt{2}}c_{min} - \eta \ge \frac{1}{2\sqrt{2}}c_{min}$ (note that $\eta \le \frac{1}{16}$ and $c_{min} \ge 1$).

    We can finally approximate each entry of $\hat{g}$ by the negative of a rational square. To do this in polynomial time, we will use the bounds
    \begin{equation}
        \label{eq:gBounds}
        \frac{c_i}{2} \le -g_i \le c_i \qquad \text{for } i = 1, \dots, m.
    \end{equation}
    To see these, recall the integral representation of $T_c(s)$ from the proof of \cref{lem:strong_concav}, in which only the term involving $\log(1 - a(t)^{\intercal}s)$ depends on $s$. Differentiating under the integral sign as in that proof, we obtain
    \[
        g_i = -\frac{1}{2\pi}\int_{0}^{\infty} t^{-1/2}\,\frac{a(t)_i}{1 - a(t)^{\intercal}s_0}\, dt, \qquad \text{where } a(t)_i = \frac{c_i^2}{t+c_i^2}.
    \]
    Each entry of $a(t)$ is between $0$ and $1$, and the entries of $s_0$ sum to $\frac{1}{2}$, so $\frac{1}{2} \le 1 - a(t)^{\intercal}s_0 \le 1$. Thus, $-g_i$ is at least $\frac{1}{2\pi}\int_{0}^{\infty} t^{-1/2}a(t)_i\, dt = \frac{c_i}{2}$ and at most twice this quantity, which shows \eqref{eq:gBounds}.

    At this point, for each $i$ we can take $\gamma_i$ to be a rational number such that $\gamma_i^2$ is within $\frac{1}{8m}\delta$ of $-\hat g_i + \frac{1}{4m}\delta$, and let $\tilde g_i = -\gamma_i^2$. Then $0 \le g_i - \tilde g_i \le \frac{1}{2m}\delta$, and $\gamma_i \neq 0$ by \eqref{eq:gBounds}. The fact that we can compute approximate square roots to this accuracy for positive rational numbers in this range is standard.
\end{proof}

\subsection{Proof of the main theorem, \cref{thm:UPPHard}}
We can show our main theorem, \cref{thm:UPPHard}, by simply combining the results in \cref{subsec:construction} and  \cref{subsec:computing}, which in total shows that there is a polynomial-time reduction from \QUAD{} to \UPP{}. Because \QUAD{} is NP-hard, this shows that \UPP{} is also NP-hard.

One thing to note about our proof is that it does not even lead to an inverse polynomial factor hardness of approximation result, as even the maximum value of the minimum eigenvalue of a generalized Cauchy matrix where $\sum_{i=1}^m c_i$ is fixed seems to be exponentially small as a function of $m$. Since $\mu$ appears in many of the numerical parameters, the numerical parameters involved in the reduction can be exponentially large in $m$.

\section{Conclusions and future directions}
The UPP is a basic optimization problem, which has been studied in various settings. Despite the fact that we have shown it is hard, empirically, many of the methods described in earlier work have good performance on practical problems, and the SDP relaxation of this problem is often close to optimal for practical problems. The proof of hardness makes use of matrices whose entries have bit complexities that grow with the input size, which is also not typically the case in practical problems. There are some explanations for this discrepancy, though it would still be interesting to develop a better practical understanding of when the UPP is hard and when it is tractable.

This work shows that when $m = n-1$ specifically, the problem is NP-hard.
One observation is that if $m$ is a constant, then the number of quadratic constraints defining $\St^{n,m}$ is $\binom{m+1}{2}$, a constant, so work of \cite{Barvinok1993, Bienstock2016} shows that it is possible to solve this problem efficiently (at least to arbitrarily high precision).
It can also be shown using a simple reduction to the $m = n-1$ case that when $m = n -k$ for any constant $k$ (or even if $k$ grows with $n$ for some rates of growth), the problem remains NP-hard. Thus, it is interesting to ask whether there is a sharp transition where $m$ becomes large enough that the problem becomes NP-hard. For example, if $m = \log(n)$, is the problem still NP-hard?

It is also open whether the UPP can be approximated up to a constant factor using any efficient algorithm, though it is known that the SDP relaxation described in this paper cannot achieve any such approximation. Other convex relaxations may be able to achieve this kind of approximation guarantee, as no hardness of approximation is known.

\section*{AI statement}
The proof of the main hardness result, and specifically the strong concavity lemma, \cref{lem:strong_concav}, was found using ChatGPT. AI tools were used in drafting and revising this paper.
\section*{Acknowledgments}
We would like to thank Henry Wolkowicz and Akshay Ramachandran for productive conversations while drafting this paper.

\bibliographystyle{plain}
\bibliography{bib.bib}
\end{document}